\documentclass[12pt]{amsart}
\usepackage[a4paper,margin=3cm]{geometry}
\usepackage{cite}
\usepackage{amsmath,amssymb,amsthm,mathtools}

\usepackage[colorlinks=true,linkcolor=blue,
            citecolor=blue,urlcolor=blue]{hyperref}

\newtheorem{theorem}{Theorem}[section]
\newtheorem{proposition}[theorem]{Proposition}
\newtheorem{lemma}[theorem]{Lemma}
\newtheorem{corollary}[theorem]{Corollary}
\theoremstyle{definition}
\newtheorem{definition}[theorem]{Definition}

\theoremstyle{remark}
\newtheorem{remark}[theorem]{Remark}

\newcommand{\R}{\mathbb R}
\newcommand{\V}{\mathcal V}
\newcommand{\Z}{\mathbb Z}
\newcommand{\mdiam}{\diamondsuit}
\newcommand{\dom}{\operatorname{dom}}
\newcommand{\epi}{\operatorname{epi}}

\title{Primal--dual optimization on metric spaces
via metric functionals}
\author{Armando W. Guti\'errez}
\address{Department of Mathematics and Systems Analysis,
Aalto University, Espoo, Finland}
\email{ext-armandow.gutierrez@aalto.fi}
\author{Olavi Nevanlinna}
\address{Department of Mathematics and Systems Analysis,
Aalto University, Espoo, Finland}
\email{olavi.nevanlinna@aalto.fi}


\begin{document}
\raggedbottom
\begin{abstract}
We develop conjugacy and primal--dual optimization on
arbitrary metric spaces using nonpositive multiples of
metric functionals. These metric-generated tests provide
representations, supports, and dual certificates without
requiring linear structure or geodesics. Under suitable 
compactness and semicontinuity assumptions, combining 
finitely many tests recovers constrained primal values 
even when optimizing over individual tests leaves a duality 
gap. For two-stage recourse problems, we construct globally 
valid cuts and establish a convergent exchange method with an
a posteriori error bound. We also study primal attainment
and escape through the weak topology generated by strict
superlevel sets of metric functionals. A recourse example
highlights the distinction between approximation and
exact certification: internal cuts approach the optimal
value, while a noninternal functional gives an exact
dual certificate and detects escape of a minimizing
sequence.
\end{abstract}

\maketitle

\section{Introduction}

Convex duality traditionally relies on the pairing
between a vector space and its dual. The resulting
affine functions serve as elementary minorants,
supporting functions, and optimization certificates.
Beyond vector spaces, a natural question is what can
replace this pairing and which elementary functions
can play these roles.

Abstract convexity addresses this question by developing
representation and duality relative to prescribed
families of functions, without requiring linear
structure. Early contributions include Fan's work
on convexity without linear structure \cite{Fan1963}
and Moreau's coupling-based formulation of duality
\cite[Section~14.c]{Moreau1966}. The theory of
$\Phi$-convexity was developed systematically by
Dolecki and Kurcyusz
\cite{DoleckiKurcyusz1976,DoleckiKurcyusz1978};
see also \cite{KutateladzeRubinov1972,Rubinov2000}.
The guiding principle is that the choice of elementary
functions determines the associated notions of
representation, conjugacy, and support.

We apply this principle to a family generated
intrinsically by a metric. Related constructions
include the negative-distance coupling used by Bartz
and Reich in their study of optimal antiderivatives
\cite{BartzReich2012}, and the asymptotic
Legendre--Fenchel conjugacy developed by Hirai on
Hadamard spaces using Busemann functions
\cite{Hirai2024}. Our construction uses normalized
distance profiles and their pointwise limits.
It is available on arbitrary metric spaces, without
assuming linear structure, geodesics, or a visual
boundary.

Let $(X,d)$ be a nonempty metric space with base point
$o$. For $w\in X$, define
\[
h_w(x)=d(x,w)-d(o,w).
\]
The pointwise closure of these profiles is denoted by
$X^\mdiam$, and its elements are called
\emph{metric functionals}. Those of the form $h_w$
are called \emph{internal}. Every metric functional
is real-valued, $1$-Lipschitz, and vanishes at $o$.
Moreover, $X^\mdiam$ is compact in the pointwise
topology; see, for example,
\cite{Gut19,Karlsson2021,GNweakconv}.

Our admissible test family is
\[
\V_X=\{-ah:a\geq0,\ h\in X^\mdiam\}.
\]
We use the evaluation coupling
\[
(x,v)\longmapsto v(x),
\qquad x\in X,\quad v\in\V_X.
\]
The elementary functions used for representation and
support are additive translates of these tests. In particular,
internal tests generate the functions
\[
x\longmapsto c-a\,d(x,w),
\qquad a\geq0,\quad c\in\R,\quad w\in X.
\]
The full family also includes tests generated by
noninternal metric functionals.

The negative sign is significant. In a general
metric space, the negative of a metric functional
need not itself be a metric functional. More
importantly for optimization, negative distance
profiles can support nonconvex functions from below
where affine minorants cannot. For example, on $\R$
with base point $0$, the function
\[
J(x)=(|x|-1)^2
\]
has a strict local maximum at $0$. No affine minorant
can touch it there, since an affine function taking
the value $1$ at $0$ cannot lie below $J$ at both
$-1$ and $1$. Nevertheless,
\[
J(x)\geq1-2|x|=J(0)-2h_0(x).
\]
Thus a negative internal test supports $J$ at that
point.

In Section~\ref{sec:preliminaries}, we develop conjugacy
and representation for the metric-generated test family
$\V_X$. A proper function agrees with its metric
biconjugate precisely when it is a supremum of additive
translates of admissible tests. Negative internal profiles
alone recover every proper, metrically lower
semicontinuous function that is bounded below.

For difference-minimization problems, representing
one function is not enough: a dual test must be
compatible with both parts of the objective.
Section~\ref{sec:primal-dual} characterizes equality
of finite primal and dual values through approximate
global separators, and equality together with dual
attainment through an exact separator. When a primal
minimizer is also available, the certificate becomes
simultaneous contact with the two functions.
Representation, pointwise support, and dual
certification are therefore distinct properties.

Combining finitely many minorants provides another
way to strengthen lower bounds. In
Section~\ref{sec:finite-family-bounds-and-recourse-cuts},
we show that, under suitable compactness and
semicontinuity assumptions, finite families recover
the constrained primal value even when the single-test
dual has a gap. For recourse problems, these minorants
serve as globally valid cuts in a master problem,
in analogy with cut-based Benders decomposition
\cite{Benders1962}.
Section~\ref{sec:exchange-method} develops an exchange
method for compact test families obtained by bounding
scales and conjugate values. Expanding these families
recovers the full metric biconjugate and, under
additional assumptions, the constrained primal value.

In Section~\ref{sec:weak-topology-primal-problem},
we study primal attainment and escape using the weak
topology $\sigma(X,X^\mdiam)$ introduced in
\cite{GutierrezNevanlinna2026}. This topology on $X$
is generated by strict superlevel sets of metric
functionals. Weak lower semicontinuity of the objective,
together with weak compactness of a suitable sublevel
set, yields primal attainment. If a weakly lower
semicontinuous objective has a finite, unattained
infimum, every minimizing net eventually leaves
every weakly compact subset. We characterize the
absence of weak cluster points through inequalities
involving finitely many metric functionals.

The recourse example in
Section~\ref{sec:global-recourse-example} connects
these themes. A noninternal metric functional gives
an exact dual certificate despite primal nonattainment
and also detects weak escape of a minimizing sequence.
Internal cuts approximate the optimal value, but
no fixed finite family of them gives an exact bound.
The example highlights the distinction between
approximation and certification and the different
roles of internal and noninternal functionals.

Section~\ref{sec:additionals} concludes with structural
properties concerning normalization and finite products,
followed by a connection with classical convex analysis.
For real normed spaces with base point $0$ and strictly
convex dual, the admissible test family $\V_X$ contains
every continuous linear functional. The upper metric
conjugate restricted to linear tests is the classical
Fenchel conjugate, and using only linear tests in the
biconjugate formula gives the classical Fenchel
biconjugate. The full family also contains nonlinear
tests, allowing representations and supports beyond
classical convexity.

\section{Metric functionals and conjugacy}
\label{sec:preliminaries}
Throughout the paper, $(X,d)$ is a nonempty metric space
with base point $o$, unless another space or base point is
specified. We write $X^\mdiam$ for its space of metric
functionals and
\[
\V_X=-\R_+X^\mdiam
\]
for the admissible test family introduced above.

The triangle inequality gives $|h_w(x)|\leq d(x,o)$ for
all $x,w\in X$. Consequently, $X^\mdiam$ is compact in the
topology of pointwise convergence: it is a closed subset of
\[
\prod_{x\in X}[-d(x,o),d(x,o)].
\]
Every metric functional is $1$-Lipschitz and vanishes at
$o$.

Unless otherwise stated, functions denoted by $f$ and $g$
have the form
\[
f:X\to\R\cup\{+\infty\},
\qquad
g:X\to\R\cup\{-\infty\},
\]
and are separately proper: each is finite at some point.
For $v\in\V_X$, their upper and lower metric
conjugates are
\[
f^\mdiam(v)=\sup_{x\in X}\{v(x)-f(x)\},
\qquad
g_\mdiam(v)=\inf_{x\in X}\{v(x)-g(x)\}.
\]
The metric biconjugate of $f$ is
\[
f^{\mdiam\mdiam}(x)
=\sup_{v\in\V_X}\{v(x)-f^\mdiam(v)\},
\qquad x\in X.
\]

All differences are interpreted in the extended-real sense.
Separate properness and the fact that every admissible test
is real-valued imply
\[
f^\mdiam(v)\in\R\cup\{+\infty\},
\qquad
g_\mdiam(v)\in\R\cup\{-\infty\}.
\]
Hence $g_\mdiam(v)-f^\mdiam(v)$ is always well defined and
belongs to $\R\cup\{-\infty\}$. Likewise, $f(x)-g(x)$
is well defined for every $x\in X$. No common point at
which both $f$ and $g$ are finite is assumed.

The conjugate definitions give the basic bounds
\[
v-f^\mdiam(v)\leq f,
\qquad
g\leq v-g_\mdiam(v).
\]
In particular, taking the supremum of the first family of
minorants gives
\[
f^{\mdiam\mdiam}\leq f.
\]
Both conjugates reverse pointwise order, and adding a real
constant to either function subtracts that constant from its
conjugate.

\begin{proposition}[Metric-functional representation]
\label{prop:lsc-recovery}
Let $f:X\to\R\cup\{+\infty\}$ be proper. Then
$f=f^{\mdiam\mdiam}$ if and only if
\[
f(x)=\sup_{i\in I}\{v_i(x)+c_i\},
\qquad x\in X,
\]
for some $v_i\in\V_X$ and $c_i\in\R$.
Every such function is metrically lower semicontinuous.

Moreover, if $f$ is metrically lower semicontinuous and
bounded below, then $f=f^{\mdiam\mdiam}$. In this case, the
representation can be chosen using only nonpositive
multiples of internal metric functionals and their
additive translates.
\end{proposition}

\begin{proof}
Suppose first that $f=f^{\mdiam\mdiam}$. Properness gives
$f^\mdiam(v)>-\infty$ for every $v\in\V_X$. Tests with
$f^\mdiam(v)=+\infty$ contribute only $-\infty$ to the
biconjugate and can be discarded. The remaining tests
give the asserted representation with
$c_v=-f^\mdiam(v)$.

Conversely, suppose that $f=\sup_i(v_i+c_i)$. Since
$v_i+c_i\leq f$, we have $f^\mdiam(v_i)\leq-c_i$, and hence
\[
f^{\mdiam\mdiam}
\geq\sup_i\{v_i-f^\mdiam(v_i)\}
\geq\sup_i(v_i+c_i)=f.
\]
Together with $f^{\mdiam\mdiam}\leq f$, this proves equality.
Every admissible test is metrically continuous, so every
supremum of its additive translates is metrically lower
semicontinuous.

Now suppose that $f$ is metrically lower semicontinuous
and bounded below by $m\in\R$. Fix $x\in X$ and
$\alpha\in\R$ with $\alpha<f(x)$. There is $r>0$ such that
$f(y)>\alpha$ whenever $d(x,y)<r$. Choose $a\geq0$ with
$\alpha-ar\leq m$ and set
\[
\ell_{x,\alpha}(y)=\alpha-a\,d(x,y).
\]
If $d(x,y)<r$, then
$\ell_{x,\alpha}(y)\leq\alpha<f(y)$; otherwise,
\[
\ell_{x,\alpha}(y)\leq\alpha-ar\leq m\leq f(y).
\]
Thus $\ell_{x,\alpha}\leq f$ on $X$. Moreover,
\[
\ell_{x,\alpha}(y)
=-ah_x(y)+\alpha-a\,d(o,x),
\qquad
\ell_{x,\alpha}(x)=\alpha.
\]
Writing $v=-ah_x$ and $c=\alpha-a\,d(o,x)$, the inequality
$v+c\leq f$ gives $f^\mdiam(v)\leq-c$. Consequently,
\[
f^{\mdiam\mdiam}(x)
\geq v(x)-f^\mdiam(v)
\geq v(x)+c
=\alpha.
\]
Taking the supremum over all real $\alpha<f(x)$ yields
$f^{\mdiam\mdiam}(x)\geq f(x)$, including when
$f(x)=+\infty$. The reverse inequality holds in general,
so $f=f^{\mdiam\mdiam}$.

Finally, every constructed minorant is an additive
translate of a nonpositive multiple of an internal metric
functional. Since these minorants lie below $f$ and attain
every real value $\alpha<f(x)$ at each $x$, their pointwise
supremum is $f$. This proves the asserted restriction on
the representing family.
\end{proof}

We call a proper function $f:X\to\R\cup\{+\infty\}$
\emph{representable} if it is a pointwise supremum of
additive translates of tests from $\V_X$. By
Proposition~\ref{prop:lsc-recovery}, this is equivalent
to $f=f^{\mdiam\mdiam}$. Representability is understood
relative to the chosen test family and does not assert
classical convexity. The next proposition expresses this
property geometrically: the epigraph of a representable
function is an intersection of sublevel sets of the
functions $(x,t)\mapsto v(x)-t$, with $v\in\V_X$.

\subsection{Epigraphs}

For $v\in\V_X$, put $\widehat v(x,t)=v(x)-t$. For
$A\subseteq X\times\R$, define
\[
\operatorname{Hull}_{\widehat\V}(A)
=\bigcap_{v\in\V_X}
\left\{(x,t):
\widehat v(x,t)\leq
\sup_{(y,s)\in A}\widehat v(y,s)\right\}.
\]

\begin{proposition}[Epigraph characterization]
For proper $f:X\to\R\cup\{+\infty\}$,
\[
\operatorname{Hull}_{\widehat\V}(\epi f)
=\epi f^{\mdiam\mdiam}.
\]
In particular, $f$ is representable if and only if its
epigraph is an intersection of sets
\[
\{(x,t)\in X\times\R:v(x)-t\leq c\},
\qquad v\in\V_X,\quad c\in\R.
\]
\end{proposition}

\begin{proof}
For every $v\in\V_X$,
\[
\sup_{(y,s)\in\epi f}\{v(y)-s\}
=
\sup_{y\in\dom f}\{v(y)-f(y)\}
=f^\mdiam(v).
\]
Consequently,
\[
\begin{aligned}
(x,t)\in\operatorname{Hull}_{\widehat\V}(\epi f)
&\iff v(x)-t\leq f^\mdiam(v)
       \quad\text{for every }v\in\V_X\\
&\iff t\geq
       \sup_{v\in\V_X}\{v(x)-f^\mdiam(v)\}\\
&\iff (x,t)\in\epi f^{\mdiam\mdiam}.
\end{aligned}
\]
Here $\epi f^{\mdiam\mdiam}$ is understood as a subset of
$X\times\R$, even if the biconjugate takes the value
$-\infty$.

If $f$ is representable, then $f=f^{\mdiam\mdiam}$.
Properness ensures that $f^\mdiam(v)>-\infty$; tests with
$f^\mdiam(v)=+\infty$ impose no restriction in the hull.
Thus $\epi f$ is an intersection of sets of the stated
form with real constants.

Conversely, suppose that
\[
\epi f
=
\bigcap_{i\in I}
\{(x,t)\in X\times\R:v_i(x)-t\leq c_i\}.
\]
Equality of the vertical sections gives
\[
f(x)=\sup_{i\in I}\{v_i(x)-c_i\}.
\]
Hence $f$ is representable by
Proposition~\ref{prop:lsc-recovery}.
\end{proof}

\subsection{Supports}

\begin{definition}
For $x\in\dom f$, define
\[
\partial^\mdiam f(x)
=\{v\in\V_X:
f(y)\geq f(x)+v(y)-v(x)\text{ for all }y\in X\}.
\]
\end{definition}

\begin{proposition}[Contact and support]
For $x\in\dom f$ and $v\in\V_X$, the following are equivalent:
\[
v\in\partial^\mdiam f(x),
\]
\[
f^\mdiam(v)=v(x)-f(x),
\]
and
\[
x\in\operatorname*{argmin}_{y\in X}\{f(y)-v(y)\}.
\]
Thus $f$ has a support at $x$ if and only if
$f^{\mdiam\mdiam}(x)=f(x)$ and the supremum defining
$f^{\mdiam\mdiam}(x)$ is attained by some
$v\in\V_X$. In particular,
\[
0\in\partial^\mdiam f(x)
\quad\Longleftrightarrow\quad
x\in\operatorname*{argmin}_X f.
\]
\end{proposition}

\begin{proof}
The defining support inequality is equivalent to
\[
v(y)-f(y)\leq v(x)-f(x)
\qquad\text{for all }y\in X.
\]
Since $x\in\dom f$, the right-hand side is real.
Taking the supremum over $y$ proves the equivalence
with $f^\mdiam(v)=v(x)-f(x)$, and rearranging proves
the equivalence with the minimization assertion.

Furthermore, the conjugate equality is equivalent to
\[
v(x)-f^\mdiam(v)=f(x).
\]
Together with $f^{\mdiam\mdiam}\leq f$, this gives the
assertion about attainment of the envelope supremum.
The final equivalence follows by taking $v=0$.
\end{proof}

Biconjugate recovery and pointwise support describe how a
single function is approximated from below. For an
optimization problem written as $f-g$, a dual test must
interact with both functions. The next section makes this
additional requirement explicit.

\section{Primal--dual theory}
\label{sec:primal-dual}

We consider the difference-minimization problem
\[
P=\inf_{x\in X}\{f(x)-g(x)\}.
\]

Under our range conventions, $f(x)-g(x)$ is finite exactly
when both $f(x)$ and $g(x)$ are finite, and equals $+\infty$
otherwise. Thus a common finite point exists if and only
if $P<+\infty$. This does not exclude $P=-\infty$.
We retain the weaker standing assumptions; whenever
$P\in\R$ is assumed, a common finite point exists
automatically.

For an admissible test $v$, its conjugates give the global
minorant $v-f^\mdiam(v)$ of $f$ and the global majorant
$v-g_\mdiam(v)$ of $g$, whenever the conjugates are finite.
Subtracting these bounds gives the associated dual value
\[
D=\sup_{v\in\V_X}
\{g_\mdiam(v)-f^\mdiam(v)\}.
\]

\begin{theorem}[Weak duality]
\label{thm:weak}
One has $D\leq P$.
\end{theorem}

\begin{proof}
Fix $v\in\V_X$. If $f^\mdiam(v)=+\infty$ or
$g_\mdiam(v)=-\infty$, its dual value is $-\infty$,
so it is at most $P$. Otherwise, both conjugates are
finite, and their defining inequalities give
\[
g_\mdiam(v)-f^\mdiam(v)\leq f(x)-g(x)
\]
at every common finite point. At all other points,
the right-hand side is $+\infty$, so the inequality
still holds. Taking the infimum over $x$ and then
the supremum over $v$ proves $D\leq P$.
\end{proof}

\begin{theorem}[Metric-functional sandwich]
Assume $P\in\R$. Then $D=P$ if and only if, for every
$\varepsilon>0$, there are $v\in\V_X$ and $c\in\R$ such that
\[
g(x)\leq v(x)+c\leq f(x)-P+\varepsilon
\qquad(x\in X).
\]
Moreover, $D=P$ with dual attainment if and only if such a
sandwich exists with $\varepsilon=0$.
\end{theorem}

\begin{proof}
Suppose first that $D=P$, and fix $\varepsilon>0$.
Choose $v\in\V_X$ such that
\[
g_\mdiam(v)-f^\mdiam(v)>P-\varepsilon.
\]
Both conjugates are finite. Set $c=-g_\mdiam(v)$.
The conjugate inequalities give
\[
g(x)\leq v(x)+c
=v(x)-g_\mdiam(v)
\leq f(x)+f^\mdiam(v)-g_\mdiam(v)
\leq f(x)-P+\varepsilon
\]
for every $x\in X$.

Conversely, suppose that for every $\varepsilon>0$ there are
$v\in\V_X$ and $c\in\R$ such that
\[
g(x)\leq v(x)+c\leq f(x)-P+\varepsilon
\qquad(x\in X).
\]
Taking the infimum and supremum in the respective inequalities
gives
\[
g_\mdiam(v)\geq-c,
\qquad
f^\mdiam(v)\leq-c-P+\varepsilon.
\]
Separate properness then ensures that both conjugates
are finite. Consequently,
\[
g_\mdiam(v)-f^\mdiam(v)\geq P-\varepsilon.
\]
Letting $\varepsilon\downarrow0$ and applying Theorem~\ref{thm:weak}
yields $D=P$.

Finally, if $D=P$ and the dual supremum is attained at $v_*$,
take
\[
c=-f^\mdiam(v_*)-P
=-g_\mdiam(v_*).
\]
The conjugate inequalities give the exact sandwich. Conversely,
an exact sandwich gives a dual value at least $P$; weak duality
then shows that the test attains the dual supremum.
\end{proof}

The sandwich separates the roles of the two functions:
$v+c$ lies above $g$ and, up to the optimal-value shift,
below $f$. Approximate sandwiches characterize equality
of values; a single exact sandwich also certifies dual
attainment. When a primal minimizer is also available,
an exact sandwich can be expressed as simultaneous
contact with the two functions at that point.

\begin{theorem}[Contact certificate]
Let $x_*\in X$ satisfy $f(x_*),g(x_*)\in\R$, and let
$v_*\in\V_X$. Then the following are equivalent:
\begin{enumerate}
\item The contact inequalities hold:
\[
g(x)-g(x_*)\leq v_*(x)-v_*(x_*)
\leq f(x)-f(x_*)
\qquad(x\in X).
\]

\item The point $x_*$ is a primal minimizer, the test $v_*$
is a dual maximizer, and there is no duality gap:
\[
g_\mdiam(v_*)-f^\mdiam(v_*)
=D=P=f(x_*)-g(x_*).
\]
\end{enumerate}
In particular, these equivalent conditions imply
$P,D\in\R$.
\end{theorem}

\begin{proof}
Suppose first that the contact inequalities hold.
Taking the infimum and supremum in the respective
inequalities, and evaluating at $x_*$, gives
\[
g_\mdiam(v_*)=v_*(x_*)-g(x_*),
\qquad
f^\mdiam(v_*)=v_*(x_*)-f(x_*).
\]
Consequently, Theorem~\ref{thm:weak} gives
\[
f(x_*)-g(x_*)
=g_\mdiam(v_*)-f^\mdiam(v_*)
\leq D\leq P\leq f(x_*)-g(x_*).
\]
Thus all values are equal, proving the second condition.

Conversely, suppose that the second condition holds.
Both conjugates are finite, and
\[
\begin{aligned}
0
&=f(x_*)-g(x_*)
  -\bigl(g_\mdiam(v_*)-f^\mdiam(v_*)\bigr)\\
&=\bigl[f^\mdiam(v_*)-v_*(x_*)+f(x_*)\bigr]
 +\bigl[v_*(x_*)-g(x_*)-g_\mdiam(v_*)\bigr].
\end{aligned}
\]
Both bracketed terms are nonnegative by the conjugate
definitions, so both vanish. The resulting equalities,
together with the conjugate bounds, yield the contact
inequalities.
\end{proof}

\section{Finite-family lower bounds and recourse cuts}
\label{sec:finite-family-bounds-and-recourse-cuts}

A single admissible test with finite upper conjugate
produces a global minorant of $f$. Subtracting $g$
gives a pointwise lower estimator of the objective
$f-g$, whose infimum over the feasible set is a
lower bound on the primal value. Combining finitely
many such minorants by taking their pointwise maximum
can strengthen this bound, even though the resulting
maximum need not belong to $\V_X$.

We show that, on a metrically compact feasible set,
finite-family bounds recover the constrained primal value
under metric-functional recovery of $f$ and metric upper
semicontinuity of $g$. This conclusion does not require
strong duality for the corresponding single-test metric
dual. We then specialize the construction to recourse
problems, where the minorants serve as cuts in a finite-cut
master problem.

\subsection{Finite-family bounds and recovery}

Let
\[
f:X\to\R\cup\{+\infty\},
\qquad
g:X\to\R\cup\{-\infty\}
\]
be separately proper, and let $K\subseteq X$ be a nonempty
feasible set. Write
\[
P_K:=\inf_{x\in K}\{f(x)-g(x)\}.
\]
All conjugates below are computed over $X$; the constraint
$x\in K$ is imposed only in the minimization defining
the bounds.

For a nonempty finite family
\[
\mathcal A=\{v_1,\ldots,v_m\}\subseteq\V_X
\]
with $f^\mdiam(v_j)<+\infty$ for every $j$, define
\[
S_{\mathcal A}(x)
=
\max_{1\leq j\leq m}
\{v_j(x)-f^\mdiam(v_j)\},
\qquad x\in X,
\]
and
\[
D_{\mathrm{fin},K}(\mathcal A)
=
\inf_{x\in K}\{S_{\mathcal A}(x)-g(x)\}.
\]
Each $S_{\mathcal A}$ is a real-valued global minorant
of $f$.

\begin{theorem}[Finite-family recovery]
\label{thm:finite-family-recovery}
Suppose that $K$ is metrically compact,
$f=f^{\mdiam\mdiam}$ on $K$, and $g$ is metrically upper
semicontinuous on $K$. If $P_K\in\R$, then
\[
\sup_{\mathcal A}
D_{\mathrm{fin},K}(\mathcal A)=P_K,
\]
where the supremum is over all nonempty finite families
$\mathcal A\subseteq\V_X$ satisfying
$f^\mdiam(v)<+\infty$ for every $v\in\mathcal A$.

For every such family $\mathcal A=\{v_1,\ldots,v_m\}$,
\[
\max_{1\leq j\leq m}
\left\{
\inf_{x\in K}\{v_j(x)-g(x)\}
-f^\mdiam(v_j)
\right\}
\leq D_{\mathrm{fin},K}(\mathcal A)\leq P_K.
\]
\end{theorem}

\begin{proof}
For every eligible family $\mathcal A=\{v_1,\ldots,v_m\}$,
the conjugate inequality gives
\[
v_j-f^\mdiam(v_j)\leq S_{\mathcal A}\leq f
\qquad(1\leq j\leq m).
\]
Subtracting $g$ and taking infima over $K$ proves the
two stated bounds.

To prove recovery, fix $\varepsilon>0$. Since $P_K$ is
finite, there exists $x_0\in K$ where both $f$ and $g$
are finite. The identity
$f(x_0)=f^{\mdiam\mdiam}(x_0)$ therefore ensures that
at least one test has finite upper conjugate.

For each $x\in K$ with $g(x)\in\R$, recovery at $x$
and the inequality $f(x)\geq P_K+g(x)$ give a test
$v_x\in\V_X$ with finite upper conjugate such that
\[
v_x(x)-f^\mdiam(v_x)-g(x)>P_K-\varepsilon.
\]
If $g(x)=-\infty$, any test with finite upper conjugate
satisfies this inequality; choose one as $v_x$.

For every test $v$ with finite upper conjugate, the
function
\[
y\longmapsto v(y)-f^\mdiam(v)-g(y)
\]
is metrically lower semicontinuous on $K$. Thus the sets
\[
U_x=
\left\{
y\in K:
v_x(y)-f^\mdiam(v_x)-g(y)>P_K-\varepsilon
\right\}
\]
form a relatively open cover of $K$. By compactness,
finitely many of them, say $U_{x_1},\ldots,U_{x_m}$,
cover $K$.

For $\mathcal A=\{v_{x_1},\ldots,v_{x_m}\}$, it follows
that
\[
S_{\mathcal A}(y)-g(y)>P_K-\varepsilon
\qquad(y\in K),
\]
and hence
\[
D_{\mathrm{fin},K}(\mathcal A)\geq P_K-\varepsilon.
\]
Since $\varepsilon>0$ is arbitrary, the upper bound
already proved yields the asserted equality.
\end{proof}

The bounds in Theorem~\ref{thm:finite-family-recovery}
show that combining minorants before minimization gives
a valid lower bound at least as strong as the best
individual test bound. Under the stated assumptions,
finite families approximate the constrained primal value
arbitrarily closely. The recovery identity on $K$ uses
the global biconjugate on $X$, so all the minorants remain
valid throughout $X$.

\subsection{Recourse cuts and finite-cut master problems}
\label{subsec:metric-benders}

Let
\[
F,Q:X\to\R\cup\{+\infty\}
\]
be proper, and let $K\subseteq X$ be a nonempty feasible
set. Consider the constrained problem
\[
P_K:=\inf_{x\in K}\{F(x)+Q(x)\}.
\]
In a two-stage interpretation, $F$ is the first-stage cost
and $Q$ is the recourse function. Taking $f=Q$ and $g=-F$
gives the difference objective $f-g=F+Q$; we retain the
additive notation to reflect the roles of the two functions.

The construction below replaces $Q$ in a master problem
by metric-functional minorants. It is analogous in spirit
to cut-based Benders decomposition \cite{Benders1962},
but the cuts here are generated by metric functionals
rather than assumed to be affine.

For $v\in\V_X$ with $Q^\mdiam(v)<+\infty$, define the
\emph{metric-functional cut}
\[
B_v(x)= v(x)-Q^\mdiam(v),
\qquad x\in X.
\]
The conjugate inequality gives
\[
B_v(x)\leq Q(x)\qquad(x\in X),
\]
so each cut is a real-valued, globally valid lower
estimator of $Q$. Its associated single-cut master bound is
\[
\inf_{x\in K}\{F(x)+B_v(x)\}.
\]

For a nonempty finite family
$\mathcal A=\{v_1,\ldots,v_m\}\subseteq\V_X$ with
$Q^\mdiam(v_j)<+\infty$ for every $j$, define
\[
B_{\mathcal A}(x)
=\max_{1\leq j\leq m}B_{v_j}(x),
\qquad x\in X,
\]
and the finite-cut master bound
\[
P_K(\mathcal A)
=\inf_{x\in K}\{F(x)+B_{\mathcal A}(x)\}.
\]
Since $B_{\mathcal A}\leq Q$ on $X$, one has
\[
\max_{v\in\mathcal A}
\inf_{x\in K}\{F(x)+B_v(x)\}
\leq P_K(\mathcal A)\leq P_K.
\]
The first inequality can be strict: combining cuts before
minimization can improve the bound.

To relate the single-cut bounds to the duality theory of
Section~\ref{sec:primal-dual}, define the indicator function
\[
\iota_K(x)=
\begin{cases}
0,&x\in K,\\
+\infty,&x\notin K,
\end{cases}
\]
and set $\widetilde F=F+\iota_K$. Then
\[
P_K=\inf_{x\in X}\{\widetilde F(x)+Q(x)\}.
\]
Whenever $K\cap\dom F\neq\varnothing$, the function
$\widetilde F$ is proper, and this is the difference
formulation with $f=Q$ and $g=-\widetilde F$.

For every test with finite $Q^\mdiam(v)$,
\[
(-\widetilde F)_\mdiam(v)-Q^\mdiam(v)
=
\inf_{x\in K}\{F(x)+B_v(x)\}.
\]
Consequently, when $\widetilde F$ is proper, the metric
dual value for the constrained formulation is the
supremum of the single-cut master bounds, with the
convention that the supremum of an empty family is
$-\infty$. Finite-cut recovery does not in general imply
strong duality for this single-test metric dual.

The next corollary establishes finite-cut recovery under
metric compactness of $K$, metric lower semicontinuity
of $F$ on $K$, and global-biconjugate recovery of $Q$
at points of $K$.

\begin{corollary}[Finite-cut recovery]
Suppose that $K$ is metrically compact, $F$ is metrically
lower semicontinuous on $K$, and
$Q=Q^{\mdiam\mdiam}$ on $K$.
If $P_K\in\R$, then
\[
\sup_{\mathcal A}P_K(\mathcal A)=P_K,
\]
where
\[
P_K(\mathcal A)
=
\inf_{x\in K}
\left\{
F(x)+
\max_{v\in\mathcal A}
\bigl(v(x)-Q^\mdiam(v)\bigr)
\right\},
\]
and the supremum is over all nonempty finite families
$\mathcal A\subseteq\V_X$ satisfying
$Q^\mdiam(v)<+\infty$ for every $v\in\mathcal A$.
\end{corollary}

\begin{proof}
Apply Theorem~\ref{thm:finite-family-recovery} with
$f=Q$ and $g=-F$. The metric lower semicontinuity of
$F$ on $K$ is equivalent to the metric upper
semicontinuity of $-F$ on $K$, and
\[
D_{\mathrm{fin},K}(\mathcal A)=P_K(\mathcal A).
\]
The conclusion follows.
\end{proof}

In particular, the recovery assumption holds whenever
$Q$ is proper, metrically lower semicontinuous, and
bounded below on $X$; see
Proposition~\ref{prop:lsc-recovery}.

\section{Compact cut families and an exchange method}
\label{sec:exchange-method}

The finite-family recovery results of the preceding
section establish the existence of arbitrarily accurate
finite-cut bounds. We now study an exchange method that
constructs such bounds for a fixed compact family of tests.

Bounding the scales and conjugate values gives compact
families whose cuts are uniformly Lipschitz and have
uniformly bounded intercepts. For each fixed family,
the exchange method converges to the problem defined by
its envelope. We then enlarge these compact families to
recover the full metric biconjugate and, under recovery
on a compact feasible set, the constrained primal value.

Throughout this section, $Q:X\to\R$ is finite-valued,
and all conjugates are computed over $X$.

\subsection{Compact families of metric-functional tests}

For $M\geq0$, define
\[
\V_M
=
\{-ah:a\in[0,M],\ h\in X^\mdiam\}.
\]
The map
\[
[0,M]\times X^\mdiam\longrightarrow\R^X,
\qquad
(a,h)\longmapsto-ah
\]
is continuous for the pointwise topology. Since
$X^\mdiam$ is compact, $\V_M$ is compact in that
topology. Every member of $\V_M$ is $M$-Lipschitz
and vanishes at $o$.

The conjugate
\[
Q^\mdiam(v)
=
\sup_{x\in X}\{v(x)-Q(x)\}
\]
is lower semicontinuous in the pointwise topology,
being a supremum of continuous coordinate maps.
Consequently, for $C\in\R$, the family
\[
\mathcal T_{M,C}
=
\{v\in\V_M:Q^\mdiam(v)\leq C\}
\]
is a closed subset of $\V_M$ and is therefore compact.

Evaluation at the base point gives
\[
Q^\mdiam(v)\geq-Q(o).
\]
Thus every $v\in\mathcal T_{M,C}$ has finite conjugate,
and
\[
-Q(o)\leq Q^\mdiam(v)\leq C.
\]
Writing
\[
B_v(x)=v(x)-Q^\mdiam(v),
\]
we obtain
\[
-Md(x,o)-C
\leq B_v(x)
\leq Md(x,o)+Q(o).
\]
Each $B_v$ is an $M$-Lipschitz global minorant of $Q$.

The two restrictions serve complementary purposes.
Bounding the scale gives a compact ambient family of
uniformly Lipschitz tests. Bounding the conjugate excludes
tests with infinite conjugate and bounds the cut intercepts
uniformly, while preserving compactness.

Whenever $\mathcal T_{M,C}$ is nonempty, define its
envelope by
\[
Q_{M,C}(x)
=
\max_{v\in\mathcal T_{M,C}}B_v(x),
\qquad x\in X.
\]
The maximum is attained because, for each fixed $x$,
the map
\[
v\longmapsto v(x)-Q^\mdiam(v)
\]
is upper semicontinuous on the compact family
$\mathcal T_{M,C}$. The preceding bounds show that
$Q_{M,C}$ is finite-valued. Moreover, it is
$M$-Lipschitz and satisfies $Q_{M,C}\leq Q$ on $X$.

\subsection{A finite-cut exchange method}

Let $K\subseteq X$ be a feasible set, and let
$F:X\to\R\cup\{+\infty\}$ be a first-stage cost.
As in the preceding section, the constraint can be
incorporated into the objective by setting
\[
\widetilde F=F+\iota_K.
\]
Then
\[
\inf_{x\in K}\{F(x)+Q(x)\}
=
\inf_{x\in X}\{\widetilde F(x)+Q(x)\},
\]
which is the difference formulation with $f=Q$ and
$g=-\widetilde F$.

When $K$ is metrically compact and $F$ is metrically
lower semicontinuous, $\widetilde F$ is also metrically
lower semicontinuous. It is proper provided that
$K\cap\dom F\neq\varnothing$. The cuts nevertheless
continue to use the global conjugate of $Q$; the
constraint is imposed only in the master minimization.

\begin{theorem}[Metric-functional exchange method]
\label{thm:exchange-method}
Let $K\subseteq X$ be nonempty and metrically compact.
Suppose that $F:X\to\R\cup\{+\infty\}$ is proper and
metrically lower semicontinuous, and that
$K\cap\dom F\neq\varnothing$.

Fix $M\geq0$ and $C\in\R$ such that
$\mathcal T_{M,C}$ is nonempty, and define
\[
P_{M,C}
=
\min_{x\in K}\{F(x)+Q_{M,C}(x)\}.
\]
Choose a nonempty finite initial family
$\mathcal A_0\subseteq\mathcal T_{M,C}$.

At iteration $k$, solve the finite-cut master problem
\[
M_k
=
\min_{x\in K}
\left\{
F(x)+\max_{v\in\mathcal A_k}B_v(x)
\right\},
\]
and choose a minimizer
\[
x_k\in\operatorname*{argmin}_{x\in K}
\left\{
F(x)+\max_{v\in\mathcal A_k}B_v(x)
\right\}.
\]
Next, choose $v_{k+1}\in\mathcal T_{M,C}$ satisfying
\[
B_{v_{k+1}}(x_k)
\geq Q_{M,C}(x_k)-\varepsilon_k,
\]
where $\varepsilon_k\geq0$ and $\varepsilon_k\to0$,
and set
\[
\mathcal A_{k+1}
=
\mathcal A_k\cup\{v_{k+1}\}.
\]

Then all master minima are attained and finite, and
\[
M_k\uparrow P_{M,C}.
\]
Every cluster point of $(x_k)$ minimizes
$F+Q_{M,C}$ on $K$.

In particular, if $Q_{M,C}=Q$ on $K$, then
\[
M_k\uparrow P_K,
\qquad
P_K:=\min_{x\in K}\{F(x)+Q(x)\},
\]
and every cluster point of $(x_k)$ is a constrained
primal minimizer.
\end{theorem}

\begin{proof}
The envelope $Q_{M,C}$ and all finite-cut envelopes
are continuous and finite-valued. Adding $F$ therefore
gives metrically lower semicontinuous objectives on $K$.
Since $K$ is compact and intersects $\dom F$, all their
minima are attained and finite.

Cuts are only added, so $(M_k)$ is nondecreasing.
Each finite-cut envelope is bounded above by $Q_{M,C}$,
and hence
\[
M_k\uparrow M_\infty\leq P_{M,C}
\]
for some $M_\infty\in\R$.

Choose a convergent subsequence of master minimizers,
\[
x_{k_j}\longrightarrow x_*\in K.
\]
For $k_\ell>k_j$, the cut generated at iteration $k_j$
belongs to $\mathcal A_{k_\ell}$. Thus
\[
\begin{aligned}
M_{k_\ell}
&\geq F(x_{k_\ell})+B_{v_{k_j+1}}(x_{k_\ell})\\
&\geq F(x_{k_\ell})+Q_{M,C}(x_{k_j})
-\varepsilon_{k_j}
-Md(x_{k_\ell},x_{k_j}).
\end{aligned}
\]
For fixed $j$, taking lower limits as $\ell\to\infty$
and using the lower semicontinuity of $F$ gives
\[
M_\infty
\geq F(x_*)+Q_{M,C}(x_{k_j})
-\varepsilon_{k_j}-Md(x_*,x_{k_j}).
\]
Letting $j\to\infty$, using the continuity of $Q_{M,C}$
and $\varepsilon_{k_j}\to0$, yields
\[
M_\infty
\geq F(x_*)+Q_{M,C}(x_*)
\geq P_{M,C}.
\]
Therefore $M_\infty=P_{M,C}$, and $x_*$ minimizes
the envelope problem. The argument applies to every
convergent subsequence of $(x_k)$, proving the
cluster-point assertion.

If $Q_{M,C}=Q$ on $K$, the envelope problem coincides
with the constrained primal problem.
\end{proof}

The theorem establishes convergence for a fixed compact
test family. Its limit is the value of the envelope
problem, which need not equal the original constrained
primal value unless an additional recovery condition
holds.

Compactness and attainment also do not provide a
computational oracle by themselves. Evaluating
$Q^\mdiam(v)$ or generating a nearly maximizing cut
may require a separate global optimization procedure.

\begin{corollary}[A posteriori error bound]
Under the assumptions of
Theorem~\ref{thm:exchange-method}, define
\[
\widehat\Delta_k
=
B_{v_{k+1}}(x_k)
-\max_{v\in\mathcal A_k}B_v(x_k).
\]
Then
\[
0\leq P_{M,C}-M_k
\leq\widehat\Delta_k+\varepsilon_k.
\]
Consequently, for any $\tau\geq0$, the condition
\[
\widehat\Delta_k+\varepsilon_k\leq\tau
\]
certifies that $M_k$ approximates $P_{M,C}$ from below
with error at most $\tau$.
\end{corollary}

\begin{proof}
Since $x_k$ minimizes the finite-cut master objective,
\[
\begin{aligned}
P_{M,C}-M_k
&\leq F(x_k)+Q_{M,C}(x_k)-M_k\\
&=Q_{M,C}(x_k)
-\max_{v\in\mathcal A_k}B_v(x_k)\\
&\leq\widehat\Delta_k+\varepsilon_k.
\end{aligned}
\]
The lower bound follows from $M_k\leq P_{M,C}$.
\end{proof}

The approximate cut gap $\widehat\Delta_k$ need not be
nonnegative, but the corrected quantity
$\widehat\Delta_k+\varepsilon_k$ is a nonnegative upper
bound on the value error.

\subsection{Expanding compact families and primal recovery}

The exchange method concerns a fixed compact family.
We next enlarge these families to recover the full
metric biconjugate. Under recovery on a compact feasible
set, this also recovers the constrained primal value.

\begin{proposition}[Expanding-family recovery]
Suppose that at least one admissible test has finite
$Q^\mdiam$. For each positive integer $n$, set
\[
\mathcal T_n
=
\{v\in\V_n:Q^\mdiam(v)\leq n\}.
\]
Choose $n_0$ such that $\mathcal T_{n_0}$ is nonempty,
and, for $n\geq n_0$, define
\[
Q_n(x)
=
\max_{v\in\mathcal T_n}B_v(x),
\qquad x\in X.
\]
Then each $\mathcal T_n$ is nonempty and compact,
each $Q_n$ is finite-valued and $n$-Lipschitz, and
\[
Q_n(x)\uparrow Q^{\mdiam\mdiam}(x)
\qquad(x\in X).
\]

Suppose, in addition, that $K\subseteq X$ is nonempty
and metrically compact, that
$F:X\to\R\cup\{+\infty\}$ is proper and metrically
lower semicontinuous, and that
\[
Q=Q^{\mdiam\mdiam}\quad\text{on }K.
\]
If
\[
P_K:=\inf_{x\in K}\{F(x)+Q(x)\}\in\R,
\]
then the minima
\[
P_n:=\min_{x\in K}\{F(x)+Q_n(x)\}
\]
are attained and finite, and
\[
P_n\uparrow P_K.
\]
Every cluster point of a sequence of minimizers
\[
x_n\in\operatorname*{argmin}_{x\in K}
\{F(x)+Q_n(x)\}
\]
is a constrained primal minimizer.

If $Q$ is also metrically continuous on $K$, then
\[
\sup_{x\in K}|Q(x)-Q_n(x)|\longrightarrow0.
\]
\end{proposition}

\begin{proof}
A test $v=-ah$ with finite conjugate belongs to
$\mathcal T_n$ whenever $n\geq a$ and
$n\geq Q^\mdiam(v)$. Thus an index $n_0$ as stated
exists. The families are increasing, so they remain
nonempty for $n\geq n_0$. Their compactness and the
properties of their envelopes follow from the preceding
construction.

Every test with finite conjugate belongs to some
$\mathcal T_n$, while tests with infinite conjugate
contribute only $-\infty$ to the biconjugate. Therefore
\[
Q_n(x)\uparrow Q^{\mdiam\mdiam}(x)
\qquad(x\in X).
\]

Since $P_K$ is finite and $Q$ is finite-valued,
$K\cap\dom F\neq\varnothing$. Each $F+Q_n$ is
metrically lower semicontinuous on the compact set $K$,
and its minimum is attained and finite. Monotonicity
and $Q_n\leq Q$ give
\[
P_n\uparrow L\leq P_K
\]
for some $L\in\R$.

Choose minimizers $x_n$ and a convergent subsequence
$x_{n_j}\to x_*\in K$. For every fixed $r\geq n_0$,
monotonicity gives, for all sufficiently large $j$,
\[
P_{n_j}\geq F(x_{n_j})+Q_r(x_{n_j}).
\]
Taking lower limits yields
\[
L\geq F(x_*)+Q_r(x_*).
\]
In particular, $F(x_*)$ is finite. Taking the supremum
over $r$ and using recovery on $K$ gives
\[
L\geq F(x_*)+Q(x_*)\geq P_K.
\]
Thus $L=P_K$, and $x_*$ is a constrained primal
minimizer. The same argument applies to every cluster
point of the sequence of minimizers.

Finally, if $Q$ is continuous on $K$, the continuous
functions $Q_n$ increase pointwise to $Q$ on the compact
set $K$. Dini's theorem gives uniform convergence.
\end{proof}

For each fixed $n$, Theorem~\ref{thm:exchange-method}
applies to $\mathcal T_n$ and produces finite-cut
master bounds converging to $P_n$. These inner
approximations can be combined with the expanding-family
limit.

Specifically, choose $\eta_n>0$ with $\eta_n\to0$,
and run the exchange method for $\mathcal T_n$ until
the a posteriori error bound is at most $\eta_n$.
Such a finite stopping index exists. Indeed, for a fixed
family $\mathcal T_n$, set
\[
E_k(x)=\max_{v\in\mathcal A_k}B_v(x).
\]
The functions $E_k$ are increasing and $n$-Lipschitz.
If the gaps $Q_n(x_k)-E_k(x_k)$ failed to tend to zero,
a convergent subsequence $x_{k_j}\to x_*$ would have
gaps bounded below by some $\delta>0$. For $\ell>j$,
the cut generated at iteration $k_j$ gives
\[
E_{k_\ell}(x_{k_\ell})
\geq Q_n(x_{k_j})-\varepsilon_{k_j}
-n d(x_{k_\ell},x_{k_j}).
\]
Since $Q_n$ is $n$-Lipschitz, this implies
\[
Q_n(x_{k_\ell})-E_{k_\ell}(x_{k_\ell})
\leq\varepsilon_{k_j}
+2n d(x_{k_\ell},x_{k_j}).
\]
Letting first $\ell\to\infty$ and then $j\to\infty$
contradicts the positive lower bound. Thus these gaps
tend to zero. Since
\[
0\leq\widehat\Delta_k+\varepsilon_k
\leq Q_n(x_k)-E_k(x_k)+\varepsilon_k,
\]
the a posteriori error bound also tends to zero.

\section{Weak topology, primal attainment, and escape}
\label{sec:weak-topology-primal-problem}

The preceding sections use pointwise compactness of
families of dual tests to construct envelopes and
finite-cut approximations. We now turn to the primal
space, where a different topology provides a framework
for studying attainment and the behavior of minimizing
nets.

Throughout this section and the final example, we consider
the topology $\sigma(X,X^\mdiam)$ introduced in
\cite{GutierrezNevanlinna2026}. It is generated by the sets
\[
\{x\in X:h(x)>c\},
\qquad h\in X^\mdiam,\quad c\in\R.
\]
We use \emph{weakly} to mean with respect to this topology.

Since metric functionals are metrically continuous, the
weak topology is coarser than the metric topology.
Every $h\in X^\mdiam$ is weakly lower semicontinuous by
construction. Consequently, every admissible test
$v=-ah$, with $a\geq0$, is weakly upper semicontinuous.

\subsection{Compact sets and finite-cut estimators}

Metric compactness has two useful consequences for the
weak topology.

\begin{lemma}[Metric compactness and the weak topology]
\label{lem:metric-compact-weak}
Every metrically compact subset of $X$ is weakly
compact and weakly closed.
\end{lemma}

\begin{proof}
Since the weak topology is coarser than the metric
topology, metric compactness implies weak compactness.

To prove weak closedness, let $K\subseteq X$ be
metrically compact and fix $x\notin K$. If $K$ is
empty, the conclusion is immediate. Otherwise, for
each $y\in K$, choose $c_y\in\R$ such that
\[
h_y(y)<c_y<h_y(x).
\]
This is possible because
\[
h_y(x)-h_y(y)=d(x,y)>0.
\]
The metrically open sets
\[
O_y=\{z\in X:h_y(z)<c_y\},
\qquad y\in K,
\]
cover $K$. Choose a finite subcover
$O_{y_1},\ldots,O_{y_m}$. Then
\[
U=
\bigcap_{j=1}^m
\{z\in X:h_{y_j}(z)>c_{y_j}\}
\]
is a weakly open neighborhood of $x$ disjoint from $K$.
Thus $X\setminus K$ is weakly open.
\end{proof}

Although metric-functional cuts are metrically continuous,
their immediate weak semicontinuity property is in the
opposite direction from the one normally used for
minimization.

\begin{proposition}[Weak upper semicontinuity of finite-cut estimators]
Let $Q:X\to\R\cup\{+\infty\}$ be proper. For every
$v\in\V_X$ with $Q^\mdiam(v)<+\infty$, the
metric-functional cut
\[
B_v=v-Q^\mdiam(v)
\]
is weakly upper semicontinuous.

Consequently, for every nonempty finite family
$\mathcal A\subseteq\V_X$ satisfying
$Q^\mdiam(v)<+\infty$ for all $v\in\mathcal A$,
the finite-cut estimator
\[
Q_{\mathcal A}(x)
=
\max_{v\in\mathcal A}
\{v(x)-Q^\mdiam(v)\}
\]
is weakly upper semicontinuous.
\end{proposition}

\begin{proof}
Every admissible test is weakly upper semicontinuous.
Properness of $Q$ ensures that $Q^\mdiam(v)>-\infty$,
so the conjugates in the statement are finite.
Subtracting these constants preserves weak upper
semicontinuity. The second assertion follows because
a finite maximum of upper semicontinuous functions
is upper semicontinuous.
\end{proof}

The finiteness of the family is essential to this
argument: an arbitrary supremum of weakly upper
semicontinuous functions need not be weakly upper
semicontinuous. Thus the proposition does not by itself
establish weak upper semicontinuity of the full metric
biconjugate or of an envelope such as $Q_{M,C}$.

For minimization, a separate issue remains. Weak upper
semicontinuity of the cuts does not imply weak lower
semicontinuity of the total master objective, so it does
not by itself yield attainment over weakly compact
feasible sets. Theorem~\ref{thm:exchange-method} instead
uses metric compactness, metric lower semicontinuity
of $F$, and metric continuity of the cut envelopes.

\subsection{Weak compactness and primal attainment}

The standard compactness argument applies when the total
primal objective is weakly lower semicontinuous. It is
enough to require compactness of one sublevel set above
the optimal value.

\begin{proposition}[Weak compactness and primal attainment]
Let $J:X\to\R\cup\{+\infty\}$ be weakly lower
semicontinuous, and suppose that
\[
P:=\inf_{x\in X}J(x)\in\R.
\]
If, for some $\alpha>P$, the sublevel set
\[
S_\alpha:=\{x\in X:J(x)\leq\alpha\}
\]
is weakly compact, then $J$ attains its infimum.
In particular, weak compactness of $X$ is sufficient
for attainment.
\end{proposition}

\begin{proof}
For each positive integer $n$, define
\[
C_n=
\left\{
x\in S_\alpha:
J(x)\leq P+\frac{\alpha-P}{n}
\right\}.
\]
Each threshold is strictly greater than $P$ and at most
$\alpha$, so the sets $C_n$ are nonempty. Weak lower
semicontinuity of $J$ makes them weakly closed in
$S_\alpha$, and they form a decreasing family.
By weak compactness,
\[
\bigcap_{n\geq1}C_n\neq\varnothing.
\]
Every point $x_*$ in this intersection satisfies
$J(x_*)\leq P$. The definition of $P$ gives the
reverse inequality, so $J(x_*)=P$.

If $X$ is weakly compact, then $S_\alpha$ is a
weakly closed subset of $X$ and is therefore weakly
compact.
\end{proof}

This is a compactness-based attainment result, rather
than an application of Ekeland's variational principle.
The latter uses metric completeness, lower
semicontinuity, and boundedness below to obtain
approximate minimizers with a variational property;
the argument here obtains an exact minimizer through
weak compactness.

The same lower semicontinuity argument describes what
happens when attainment fails. If $J$ has a finite,
unattained infimum, no minimizing net can have a weak
cluster point in $X$. Indeed, a subnet converging to
such a point, together with weak lower semicontinuity,
would produce a minimizer. Consequently, every sublevel
set $\{J\leq\alpha\}$ with $\alpha>P$ fails to be
weakly compact.

\subsection{Certificates of escape}

The absence of weak cluster points can be expressed
directly in terms of metric functionals. The finite
families in the following criterion correspond to the
finite intersections defining basic weak neighborhoods.

\begin{proposition}[Metric-functional criterion for escape]
\label{prop:weak-escape}
Let $(x_i)$ be a net in $X$. The following are equivalent:
\begin{enumerate}
\item $(x_i)$ has no weak cluster point in $X$;

\item for every $x\in X$, there exist a nonempty finite
family $h_1,\ldots,h_m\in X^\mdiam$ and
$\varepsilon>0$ such that, eventually,
\[
\min_{1\leq j\leq m}
\{h_j(x_i)-h_j(x)\}\leq-\varepsilon.
\]
\end{enumerate}
If these conditions hold, then $(x_i)$ is eventually
outside every weakly compact subset of $X$, and hence
outside every metrically compact subset.

In particular, it is sufficient that, for every $x\in X$,
there exist $h\in X^\mdiam$ and $\varepsilon>0$ such that
\[
h(x_i)\leq h(x)-\varepsilon
\]
eventually.
\end{proposition}

\begin{proof}
Suppose first that $(x_i)$ has no weak cluster point,
and fix $x\in X$. There is a weak neighborhood of $x$
that the net eventually avoids. It contains a basic
neighborhood of the form
\[
U=
\bigcap_{j=1}^m
\{y\in X:h_j(y)>h_j(x)-\varepsilon_j\},
\]
where $h_1,\ldots,h_m\in X^\mdiam$ and
$\varepsilon_j>0$. The family can be taken nonempty,
since the net cannot eventually avoid $X$.

Eventually, at least one defining inequality for $U$
fails. Setting $\varepsilon=\min_j\varepsilon_j$
therefore gives
\[
\min_{1\leq j\leq m}
\{h_j(x_i)-h_j(x)\}\leq-\varepsilon.
\]

Conversely, suppose that the finite-family condition
holds. For each $x\in X$, the set
\[
U_x=
\bigcap_{j=1}^m
\left\{
y\in X:h_j(y)>h_j(x)-\frac{\varepsilon}{2}
\right\}
\]
is a weakly open neighborhood of $x$ that the net
eventually avoids. Thus $x$ is not a weak cluster
point. Since $x$ was arbitrary, the net has no weak
cluster point in $X$.

Finally, let $K\subseteq X$ be weakly compact.
For each $x\in K$, choose a weakly open neighborhood
$U_x$ that the net eventually avoids. Finitely many
of these neighborhoods cover $K$. The net eventually
avoids all of them simultaneously and is therefore
eventually outside $K$. The assertion for metrically
compact sets follows from
Lemma~\ref{lem:metric-compact-weak}.

The final sufficient condition is the case $m=1$.
\end{proof}

The finite-family condition is equivalent to the absence
of weak cluster points. The simpler condition using one
functional for each candidate point is sufficient, but
need not be necessary.

Combining this criterion with the attainment discussion
gives a qualitative description of nonattainment:
if a weakly lower semicontinuous objective has a finite,
unattained infimum, every minimizing net eventually
leaves every weakly compact subset of $X$.

\begin{remark}[Primal formulations and constraints]
The preceding results apply to either primal formulation
used in this paper. For $J=f-g$, it is sufficient that
$f$ be weakly lower semicontinuous and $g$ be weakly
upper semicontinuous. For $J=F+Q$, it is sufficient
that both $F$ and $Q$ be weakly lower semicontinuous.
These conditions are sufficient, not necessary:
in either case it is enough that the total objective
$J$ itself be weakly lower semicontinuous.

A constraint $x\in K$ can be incorporated through
$J+\iota_K$, where $\iota_K$ is the indicator function
of $K$, equal to $0$ on $K$ and $+\infty$ outside $K$.
If $J$ is weakly lower semicontinuous and $K$ is weakly
closed, then $J+\iota_K$ is weakly lower semicontinuous.
In particular, this applies whenever $K$ is metrically
compact, by Lemma~\ref{lem:metric-compact-weak}.

Alternatively, minimization can be considered directly
on a weakly compact feasible set $K$: if $J|_K$ is
weakly lower semicontinuous and its infimum is finite,
then that infimum is attained.
\end{remark}

\section{A recourse problem with noninternal certification and weak escape}
\label{sec:global-recourse-example}

This example brings together metric-functional cuts,
dual attainment, and weak escape. The primal infimum
is finite but is not attained. A noninternal metric
functional generates an exact single-cut master bound,
whereas every fixed finite family of internal cuts
gives a strictly smaller bound. Nevertheless, even
single internal cuts approximate the optimal value
arbitrarily closely.

The example also shows that noninternality alone does
not ensure a useful cut: some noninternal functionals
generate only nonzero tests with infinite upper
conjugates. Finally, the functional providing the exact
dual certificate also detects weak escape of a
minimizing sequence.

The construction illustrates the cut and duality
results of the preceding sections. It does not invoke
Theorem~\ref{thm:exchange-method}, whose compact-feasibility
assumption is not satisfied here.

\subsection{The metric space and the primal problem}

Let
\[
K=\{0,1\}^{\mathbb N}.
\]
For distinct $s,t\in K$, let $k(s,t)$ be the first
coordinate at which they differ, and define
\[
\varrho(s,t)=
\begin{cases}
2^{-k(s,t)},&s\neq t,\\
0,&s=t.
\end{cases}
\]
The space $(K,\varrho)$ is compact. Let $S\subset K$
be the set of eventually-zero sequences. Then $S$
is countable and dense in $K$, but $S\neq K$.

Set
\[
X=\Z\times S,
\qquad
d((m,s),(n,t))=|m-n|+\varrho(s,t),
\]
with base point $o=(0,\mathbf0)$. Its metric completion
is $\Z\times K$.

Fix $q\in K\setminus S$ and define
\[
\rho(m,s)=|m|+\varrho(s,q).
\]
Thus $\rho$ is the restriction to $X$ of the distance
to $(0,q)$ in the completion. In particular, it is
$1$-Lipschitz and satisfies
\[
\rho(x)>0\quad(x\in X),
\qquad
\inf_{x\in X}\rho(x)=0.
\]

Let $R>0$ and $\eta>0$. Define the first-stage cost
and recourse function by
\[
F(x)=2\eta\rho(x),
\qquad
Q(x)=\min_{r\geq0}\{\eta r:r\geq R-\rho(x)\}.
\]
The recourse problem is feasible for every $x$, and
\[
Q(x)=\eta(R-\rho(x))_+.
\]
Both $F$ and $Q$ are finite-valued and metrically
continuous.

We consider
\[
P=\inf_{x\in X}\{F(x)+Q(x)\}.
\]
Writing $J=F+Q$, we have
\[
J(x)=
\begin{cases}
\eta(R+\rho(x)),&\rho(x)\leq R,\\
2\eta\rho(x),&\rho(x)>R.
\end{cases}
\]
Since $\rho$ is everywhere positive but has infimum
zero,
\[
P=\eta R,
\]
and the primal infimum is not attained.

Choose $s_j\in S$ such that $\varrho(s_j,q)\to0$, and set
\[
x_j=(0,s_j).
\]
Then
\[
\rho(x_j)=\varrho(s_j,q)\to0,
\qquad
J(x_j)\to P.
\]
This minimizing sequence will also be used to evaluate
cut bounds and establish weak escape.

Taking $f=Q$ and $g=-F$, we obtain the difference
formulation of Section~\ref{sec:primal-dual}. Its
single-test metric dual value is
\[
D=
\sup_{v\in\V_X}
\left\{
(-F)_\mdiam(v)-Q^\mdiam(v)
\right\}
=
\sup_{v\in\V_X}
\left\{
\inf_{x\in X}\{F(x)+v(x)\}-Q^\mdiam(v)
\right\}.
\]
As in Section~\ref{subsec:metric-benders}, every test
with finite upper conjugate generates the globally
valid cut
\[
B_v=v-Q^\mdiam(v),
\]
and its dual objective equals the single-cut master bound
\[
(-F)_\mdiam(v)-Q^\mdiam(v)
=
\inf_{x\in X}\{F(x)+B_v(x)\}.
\]

\subsection{The metric functionals}

For $p\in K$, define
\[
b_p(s)=\varrho(s,p)-\varrho(\mathbf0,p),
\qquad s\in S.
\]
For $N\in\Z$, put
\[
h_{N,p}(m,s)=|m-N|-|N|+b_p(s).
\]
The integer-escape functionals are
\[
h_{+\infty,p}(m,s)=-m+b_p(s),
\qquad
h_{-\infty,p}(m,s)=m+b_p(s).
\]

\begin{proposition}[Metric functionals of the example]
The metric-functional space of $X$ is
\[
\begin{aligned}
X^\mdiam
={}&\{h_{N,p}:N\in\Z,\ p\in K\}\\
&{}\cup\{h_{+\infty,p}:p\in K\}
\cup\{h_{-\infty,p}:p\in K\}.
\end{aligned}
\]
Its internal functionals are precisely $h_{N,p}$ with
$N\in\Z$ and $p\in S$. Every finite-layer functional
$h_{N,p}$ is bounded below, whereas every integer-escape
functional is noninternal and unbounded both above
and below.
\end{proposition}

\begin{proof}
Let
\[
u_N(m)=|m-N|-|N|,
\qquad N\in\Z.
\]
Equip
\[
\overline{\Z}=\Z\cup\{-\infty,+\infty\}
\]
with its two-ended compactification topology: integers
are isolated, and neighborhoods of either end contain
the corresponding integer tails. The map
$N\mapsto u_N$ extends continuously in the pointwise
topology by setting
\[
u_{+\infty}(m)=-m,
\qquad
u_{-\infty}(m)=m.
\]
Indeed, for fixed $m$, these formulas agree with $u_N(m)$
for all sufficiently large positive or negative $N$,
respectively.

The map $p\mapsto b_p$ from $K$ to $\R^S$ is also
pointwise continuous. Consequently,
\[
\overline{\Z}\times K\longrightarrow\R^X,
\qquad
(\nu,p)\longmapsto
\bigl[(m,s)\mapsto u_\nu(m)+b_p(s)\bigr]
\]
has compact, hence closed, image. For $(N,p)\in\Z\times S$,
its image is the internal profile centered at $(N,p)$.
Since $\Z\times S$ is dense in $\overline{\Z}\times K$,
the image is exactly the pointwise closure of the
internal profiles. This proves the classification.

To identify which finite-layer functionals are internal,
suppose that $h_{N,p}=h_{M,t}$ with $t\in S$.
Evaluation on $(m,\mathbf0)$ gives $u_N=u_M$, hence
$N=M$: the function $u_N$ has its unique minimum at $N$.
Evaluation on $(0,s)$ then gives $b_p=b_t$ on $S$.
These functions extend continuously to $K$; evaluating
their equality at $p$ and $t$ yields
$\varrho(p,t)=0$. Thus $p=t\in S$.

Finally,
\[
|m-N|-|N|\geq-|N|,
\]
and $b_p$ is bounded, so every finite-layer functional
is bounded below. The integer-escape functionals are
unbounded in both directions as $m$ varies. They
therefore cannot be internal.
\end{proof}

This classification distinguishes completion points from
metric functionals. Points $(N,p)$ in $\Z\times K$
generate the finite-layer functionals, while the
metric-functional space also contains the two
integer-escape families. The argument above is a two-factor instance of
Proposition~\ref{prop:product-metric-functionals},
which characterizes metric functionals on finite
products equipped with the sum metric.

We now compare the cuts generated by internal
functionals, noninternal finite-layer functionals,
and integer-escape functionals.

\subsection{An exact noninternal certificate}

Set
\[
c=\varrho(\mathbf0,q),
\qquad
h=h_{0,q}=\rho-c.
\]
Since $q\notin S$, the functional $h$ is noninternal.
Consider
\[
v=-\eta h=-\eta\rho+\eta c.
\]
For every $x\in X$,
\[
v(x)-Q(x)
=
\eta c-\eta\{\rho(x)+(R-\rho(x))_+\}
\leq\eta(c-R).
\]
Equality holds whenever $\rho(x)\leq R$, and such
points exist because $\inf_X\rho=0$. Hence
\[
Q^\mdiam(v)=\eta(c-R),
\qquad
B_v(x)=\eta(R-\rho(x)).
\]
It follows that
\[
F(x)+B_v(x)=\eta(R+\rho(x)),
\]
and therefore
\[
\inf_{x\in X}\{F(x)+B_v(x)\}=\eta R=P.
\]
By Theorem~\ref{thm:weak}, $D=P$ and $v$ is a dual
maximizer. Neither the primal problem nor this
single-cut master problem attains its infimum.

The cut $B_v$ agrees with $Q$ when $\rho\leq R$.
The zero test supplies the remaining part. Since the
integer coordinate is unbounded, $Q$ vanishes at some
points of $X$, and thus
\[
Q^\mdiam(0)=0,
\qquad
B_0=0.
\]
Consequently,
\[
Q=\max\{B_v,B_0\}
\quad\text{on }X.
\]
By Proposition~\ref{prop:lsc-recovery}, this also gives
\[
Q=Q^{\mdiam\mdiam}.
\]

\subsection{Internal cuts: strict gaps and approximation}

No fixed finite family of internal cuts gives an exact
master bound. Nevertheless, a single internal cut can
approximate $P$ arbitrarily closely.

Fix $z\in X$ and $a\geq0$, and write
\[
r=\rho(z)>0,
\qquad
c_z=d(o,z),
\qquad
v_z=-ah_z.
\]
Its conjugate is finite, since
\[
v_z(x)=a\{c_z-d(x,z)\}\leq ac_z,
\qquad Q(x)\geq0.
\]
Evaluation at $z$ gives
\[
Q^\mdiam(v_z)\geq ac_z-Q(z).
\]
Moreover,
\[
d(x_j,z)\to r,
\qquad F(x_j)\to0.
\]
Therefore
\[
\begin{aligned}
\lim_{j\to\infty}\{F(x_j)+B_{v_z}(x_j)\}
&=a(c_z-r)-Q^\mdiam(v_z)\\
&\leq Q(z)-ar\\
&<\eta R=P,
\end{aligned}
\]
where the last inequality follows from
$Q(z)=\eta(R-r)_+<\eta R$.

For a nonempty finite family
$\mathcal A=\{v_1,\ldots,v_m\}$ of scaled internal tests,
each of these limits is strictly below $P$. Hence
\[
\begin{aligned}
\inf_{x\in X}\{F(x)+B_{\mathcal A}(x)\}
&\leq
\lim_{j\to\infty}\{F(x_j)+B_{\mathcal A}(x_j)\}\\
&=
\max_{1\leq i\leq m}
\lim_{j\to\infty}\{F(x_j)+B_{v_i}(x_j)\}\\
&<P.
\end{aligned}
\]

To quantify the approximation, choose $z$ with
$r=\rho(z)<R$ and take $v_z=-\eta h_z$.
Because $Q=\eta(R-\rho)_+$ is $\eta$-Lipschitz,
\[
Q(z)-Q(x)\leq\eta d(x,z).
\]
Thus
\[
v_z(x)-Q(x)
\leq\eta c_z-Q(z),
\]
with equality at $x=z$. It follows that
\[
Q^\mdiam(v_z)=\eta(c_z+r-R),
\qquad
B_{v_z}(x)=\eta\{R-r-d(x,z)\}.
\]

The triangle inequality in the completion gives
\[
d(x,z)\leq\rho(x)+r.
\]
Consequently,
\[
F(x)+B_{v_z}(x)
\geq\eta\{R-2r+\rho(x)\}.
\]
Along $(x_j)$, the left-hand side tends to
$\eta(R-2r)$, so
\[
\inf_{x\in X}\{F(x)+B_{v_z}(x)\}
=\eta(R-2r).
\]
The gap is exactly $2\eta r$. Choosing
$z=(0,p)$ with $p\in S$ approaching $q$ makes
$r=\varrho(p,q)$ arbitrarily small.

Thus the supremum of the single-cut master bounds
generated by internal tests equals $P$, although no
individual internal test, and no finite family of
internal tests, gives an exact bound.

\subsection{Integer-escape tests}

The integer-escape functionals behave differently from
the finite-layer functional $h_{0,q}$.

Fix $p\in K$ and $a>0$. For any fixed $s\in S$,
\[
-a h_{+\infty,p}(m,s)=am-a b_p(s)\to+\infty
\quad\text{as }m\to+\infty.
\]
Along the same sequence, $\rho(m,s)\to+\infty$,
so $Q(m,s)=0$ eventually. Therefore
\[
Q^\mdiam(-a h_{+\infty,p})=+\infty.
\]
Similarly, letting $m\to-\infty$ gives
\[
Q^\mdiam(-a h_{-\infty,p})=+\infty.
\]

Among tests generated by the integer-escape functionals,
only the zero test has finite upper conjugate. Its cut
is $B_0=0$, and its master bound is
\[
\inf_{x\in X}\{F(x)+B_0(x)\}=0,
\]
with gap $\eta R$.

Noninternal functionals therefore need not have the same
optimization behavior. The finite-layer functional
$h_{0,q}$ generates an exact dual certificate, whereas
the nonzero integer-escape tests do not generate finite
cuts.

\subsection{Weak semicontinuity and escape}

Since $\rho=h+c$ and $h\in X^\mdiam$, the function
$\rho$ is weakly lower semicontinuous. The scalar function
\[
t\longmapsto2t+(R-t)_+,
\qquad t\geq0,
\]
is continuous and nondecreasing. Hence
\[
J=\eta\{2\rho+(R-\rho)_+\}
\]
is weakly lower semicontinuous.

The same functional $h$ also certifies escape. We have
\[
h(x_j)=\rho(x_j)-c\to-c,
\qquad
h(x)=\rho(x)-c>-c
\quad(x\in X).
\]
For each $x\in X$, set $\varepsilon_x=\rho(x)/2>0$.
Eventually,
\[
h(x_j)\leq h(x)-\varepsilon_x.
\]
Proposition~\ref{prop:weak-escape} therefore shows that
$(x_j)$ has no weak cluster point and is eventually
outside every weakly compact subset of $X$.

The example exhibits two complementary roles of the
noninternal metric functional $h=h_{0,q}$. Its negative
multiple generates a cut whose master bound equals the
primal infimum, while $h$ itself separates the minimizing
sequence from every candidate weak cluster point.
The same functional therefore links dual attainment
to primal escape.

\section{Normalization and finite-product structure}
\label{sec:additionals}

We conclude with structural properties of the
metric-functional construction. Changing the base point
changes only the normalization of the tests, not their
conjugate minorants or dual values. On finite products
equipped with the sum metric, metric functionals decompose
uniquely across the factors. For separable objectives,
the conjugates also separate, although the dual
optimization remains coupled through a common scale.

\subsection{Independence of the base point}

\begin{proposition}[Change of base point]
Let $\V_o$ and $\V_p$ be the admissible test families
obtained by using $o$ and $p$, respectively, as base
points. The map
\[
N:\V_o\to\V_p,
\qquad
N(v)=v-v(p),
\]
is a bijection, with inverse
\[
N^{-1}(u)=u-u(o).
\]

Write $f^\mdiam_o$ and $f^\mdiam_p$ for the upper
conjugates associated with these families, and use
analogous notation for the lower conjugates. Then,
for every $v\in\V_o$,
\[
f^\mdiam_p(N(v))
=f^\mdiam_o(v)-v(p),
\qquad
g_{\mdiam,p}(N(v))
=g_{\mdiam,o}(v)-v(p).
\]
Consequently,
\[
g_{\mdiam,p}(N(v))-f^\mdiam_p(N(v))
=
g_{\mdiam,o}(v)-f^\mdiam_o(v),
\]
and
\[
N(v)(x)-f^\mdiam_p(N(v))
=
v(x)-f^\mdiam_o(v)
\qquad(x\in X).
\]

In particular, the dual value, the conjugate minorants,
and the metric biconjugate are independent of the
base point. The map $N$ carries dual maximizers and
supporting tests for one normalization to those for
the other. The weak topology generated by metric
functionals is also independent of the base point.
\end{proposition}

\begin{proof}
The internal functionals normalized at $o$ and $p$
satisfy
\[
h_w^{(p)}
=h_w^{(o)}-h_w^{(o)}(p).
\]
The map
\[
h\longmapsto h-h(p)
\]
is continuous for the pointwise topology. Taking
pointwise limits of internal functionals therefore
shows that it maps metric functionals normalized at
$o$ to those normalized at $p$. Interchanging the
base points gives its inverse.

Thus, if $v=-ah$ is in $\V_o$, then
\[
N(v)=-a\{h-h(p)\}\in\V_p.
\]
Since $v(o)=0$, the inverse on the test families is
$u\mapsto u-u(o)$.

Subtracting the real constant $v(p)$ commutes with
the extended-real supremum and infimum, giving
\[
\begin{aligned}
f^\mdiam_p(N(v))
&=\sup_{x\in X}\{v(x)-v(p)-f(x)\}\\
&=f^\mdiam_o(v)-v(p),
\end{aligned}
\]
and similarly
\[
g_{\mdiam,p}(N(v))
=g_{\mdiam,o}(v)-v(p).
\]
The dual-objective and minorant identities follow.
Bijectivity then gives invariance of the dual value
and biconjugate, together with the correspondence
of dual maximizers.

The support inequalities are preserved because
\[
N(v)(y)-N(v)(x)=v(y)-v(x).
\]
Finally, adding constants to the generating metric
functionals does not change the topology generated
by their strict superlevel sets.
\end{proof}

Thus the base point is a normalization device rather
than an additional geometric restriction. In particular,
representability and the cuts used in the preceding
sections do not depend on its choice.

\subsection{Metric functionals on finite products}

\begin{proposition}[Finite products]
\label{prop:product-metric-functionals}
Let $(X_i,d_i)$, $i=1,\ldots,n$, be nonempty metric
spaces with base points $o_i$, where $n\geq1$.
Equip
\[
X=\prod_{i=1}^n X_i
\]
with the sum metric
\[
d(x,y)=\sum_{i=1}^n d_i(x_i,y_i)
\]
and base point $o=(o_1,\ldots,o_n)$. Then
\[
X^\mdiam
=
\left\{
\sum_{i=1}^n h_i\circ\pi_i:
h_i\in X_i^\mdiam
\right\},
\]
where $\pi_i:X\to X_i$ is the coordinate projection.
The factor functionals in this decomposition are
uniquely determined.

Consequently,
\[
\V_X
=
\left\{
-a\sum_{i=1}^n h_i\circ\pi_i:
a\geq0,\ h_i\in X_i^\mdiam
\right\}.
\]
The scale $a$ is shared by all coordinates.
\end{proposition}

\begin{proof}
Consider the pointwise continuous map
\[
\Phi:\prod_{i=1}^n X_i^\mdiam\longrightarrow\R^X,
\qquad
\Phi(h_1,\ldots,h_n)
=\sum_{i=1}^n h_i\circ\pi_i.
\]
Its domain is compact, so its image is compact and
hence closed in $\R^X$.

For $z=(z_1,\ldots,z_n)\in X$, the internal profile
decomposes as
\[
h_z(x)
=
\sum_{i=1}^n
\{d_i(x_i,z_i)-d_i(o_i,z_i)\}.
\]
Thus the image of $\Phi$ contains every internal
profile on $X$, and therefore contains $X^\mdiam$.

Conversely, internal profiles are dense in each
$X_i^\mdiam$, so their finite Cartesian product is
dense in $\prod_i X_i^\mdiam$. Continuity of $\Phi$
then shows that every element of its image is a
pointwise limit of internal profiles on $X$.
Hence its image is exactly $X^\mdiam$.

Evaluation on the $i$th coordinate slice recovers
$h_i$, since all other factor functionals vanish
at their base points. This proves uniqueness.
The formula for $\V_X$ follows from
$\V_X=-\R_+X^\mdiam$.
\end{proof}

The common scale is a genuine restriction: the product
test family need not contain sums of factor tests
chosen with independent scales. For example, on $\R^2$
with the sum metric and base point $(0,0)$, the function
\[
\widetilde v(x_1,x_2)=-|x_1|-2|x_2|
\]
does not belong to $\V_{\R^2}$.

Indeed, every metric functional on $\R$ is either
\[
t\longmapsto |t-w|-|w|,
\qquad w\in\R,
\]
or one of the functions $t\mapsto t$ and $t\mapsto-t$.
A representation $\widetilde v=-a(h_1+h_2)$ would give,
on the coordinate slices,
\[
ah_1(t)=|t|,
\qquad
ah_2(t)=2|t|.
\]
The first identity forces $a=1$ and $h_1(t)=|t|$,
whereas the second forces $a=2$ and $h_2(t)=|t|$,
a contradiction.

\subsection{Separable objectives and the common scale}

The product characterization gives separable conjugate
formulas. These formulas preserve the common scale
rather than allowing each factor to choose its scale
independently.

\begin{proposition}[Separable metric conjugates]
Let $X=\prod_{i=1}^n X_i$ carry the sum metric and
the product base point. For each $i$, let
\[
f_i:X_i\to\R\cup\{+\infty\},
\qquad
g_i:X_i\to\R\cup\{-\infty\}
\]
be separately proper, and define
\[
f=\sum_{i=1}^n f_i\circ\pi_i,
\qquad
g=\sum_{i=1}^n g_i\circ\pi_i.
\]
Then $f$ and $g$ are separately proper.

For $a\geq0$ and $h_i\in X_i^\mdiam$, set
\[
v=-a\sum_{i=1}^n h_i\circ\pi_i.
\]
Then
\[
f^\mdiam(v)
=
\sum_{i=1}^n f_i^\mdiam(-ah_i),
\qquad
g_\mdiam(v)
=
\sum_{i=1}^n (g_i)_\mdiam(-ah_i).
\]
All sums in these identities are well defined.
\end{proposition}

\begin{proof}
Choosing independently a finite point of each $f_i$
shows that $f$ is proper. The same argument applies
to $g$.

Set
\[
\varphi_i(x_i)=-ah_i(x_i)-f_i(x_i),
\qquad
A_i=\sup_{x_i\in X_i}\varphi_i(x_i).
\]
Each $\varphi_i$ is finite somewhere and takes values
in $\R\cup\{-\infty\}$, so
$A_i\in\R\cup\{+\infty\}$.

If all $A_i$ are finite, then
\[
\sup_{x\in X}\sum_{i=1}^n\varphi_i(x_i)
\leq\sum_{i=1}^n A_i.
\]
For every $\varepsilon>0$, independent choices with
\[
\varphi_i(x_i)>A_i-\frac{\varepsilon}{n}
\]
give the reverse inequality up to $\varepsilon$.
If some $A_j=+\infty$, fix the other coordinates
where their $\varphi_i$ are finite and let
$\varphi_j(x_j)$ become arbitrarily large.
In either case,
\[
f^\mdiam(v)
=
\sup_{x\in X}\sum_{i=1}^n\varphi_i(x_i)
=
\sum_{i=1}^n A_i.
\]

For the lower conjugate, set
\[
\psi_i(x_i)=-ah_i(x_i)-g_i(x_i),
\qquad
B_i=\inf_{x_i\in X_i}\psi_i(x_i).
\]
Now $\psi_i$ is finite somewhere and takes values
in $\R\cup\{+\infty\}$, so
$B_i\in\R\cup\{-\infty\}$.
Independent approximate minimizers give
\[
\inf_{x\in X}\sum_{i=1}^n\psi_i(x_i)
=\sum_{i=1}^n B_i
\]
when all $B_i$ are finite. If some $B_j=-\infty$,
the same identity follows by fixing the other
coordinates at finite values and letting
$\psi_j(x_j)$ become arbitrarily negative.
This proves the lower-conjugate formula.
\end{proof}

Consequently, the product dual value has the representation
\[
D=
\sup_{\substack{a\geq0\\h_i\in X_i^\mdiam}}
\sum_{i=1}^n
\left\{
(g_i)_\mdiam(-ah_i)
-f_i^\mdiam(-ah_i)
\right\}.
\]
Each summand belongs to $\R\cup\{-\infty\}$, so
the sum inside the supremum is always well defined.
Although the conjugates separate across coordinates,
the dual optimization remains coupled through $a$.

For comparison, define the factor dual values
\[
D_i=
\sup_{u_i\in\V_{X_i}}
\{(g_i)_\mdiam(u_i)-f_i^\mdiam(u_i)\}.
\]
Whenever the extended-real sum $\sum_i D_i$ is
well defined,
\[
D\leq\sum_{i=1}^n D_i.
\]
Indeed, each factor contribution is bounded above
by its factor dual value. If some $D_i=-\infty$,
every product test has dual value $-\infty$; otherwise
the comparison follows directly by summing the bounds.

In particular, the sum is well defined when every
factor primal value
\[
P_i:=\inf_{x_i\in X_i}\{f_i(x_i)-g_i(x_i)\}
\]
belongs to $\R$, because Theorem~\ref{thm:weak} gives
$D_i\leq P_i$ and hence
$D_i\in\R\cup\{-\infty\}$.

Equality of the product dual value with the sum of
the factor dual values is not implied by the
separable-conjugate formulas alone. It requires
additional compatibility between the scales used
by the factor tests. Understanding this compatibility
is a natural question for further study of separable
metric-functional optimization problems.

\subsection{Linear tests and classical Fenchel conjugacy}

The preceding results concern arbitrary metric spaces.
We conclude with a specialization to real normed spaces.
When the dual norm is strictly convex, the admissible
test family contains all continuous linear functionals.
Classical Fenchel conjugacy is then recovered by
restricting the metric construction to these tests.

\begin{proposition}[Classical linear tests]
Let $X$ be a real normed space with base point $0$,
and suppose that $X^*$ is strictly convex. Then every
norm-one functional in $X^*$ belongs to $X^\mdiam$,
and consequently
\[
X^*\subseteq\V_X.
\]

For every proper $f:X\to\R\cup\{+\infty\}$,
\[
f^\mdiam(\ell)=f^*(\ell)
\qquad(\ell\in X^*),
\]
where $f^*$ denotes the classical Fenchel conjugate.
Moreover, using only linear tests in the biconjugate
formula gives
\[
\sup_{\ell\in X^*}
\{\ell(x)-f^\mdiam(\ell)\}=f^{**}(x),
\qquad x\in X.
\]
Thus
\[
f^{**}\leq f^{\mdiam\mdiam}\leq f.
\]
If $f$ is also convex and metrically lower
semicontinuous, then
\[
f^{**}=f^{\mdiam\mdiam}=f.
\]
\end{proposition}

\begin{proof}
If $X=\{0\}$, the conclusions are immediate.
First suppose that $X$ is a nonzero Banach space.

For every unit vector $u\in X$, Hahn--Banach gives
a norming functional $j_u\in X^*$ satisfying
\[
\|j_u\|=1,
\qquad
j_u(u)=1.
\]
This functional is unique: if two distinct unit
functionals normed $u$, their midpoint would also
have norm one, contradicting strict convexity of $X^*$.

Fix $x\in X$. For sufficiently large $t$, choose
a norming functional $j_t$ for $u-x/t$, so that
\[
\|j_t\|=1,
\qquad
j_t(u-x/t)=\|u-x/t\|.
\]
Since $j_u(u)=1$ and $j_t(u)\leq1$, we obtain
\[
-j_u(x)
\leq \|x-tu\|-t
\leq -j_t(x).
\]
Moreover,
\[
j_t(u)=\|u-x/t\|+\frac{j_t(x)}{t}\longrightarrow1.
\]

By Banach--Alaoglu, the dual unit ball is weak-* compact.
Every weak-* cluster point $j$ of $(j_t)$ as
$t\to+\infty$ satisfies $j(u)=1$ and $\|j\|\leq1$,
so it is a norming functional for $u$. Uniqueness
therefore gives $j=j_u$. Compactness then implies
$j_t\to j_u$ weak-*, and in particular
$j_t(x)\to j_u(x)$. The preceding inequalities yield
\[
\lim_{t\to+\infty}\{\|x-tu\|-t\}=-j_u(x).
\]
Thus $-j_u$ is a pointwise limit of internal profiles
and belongs to $X^\mdiam$. Applying the same argument
to $-u$ also gives $j_u\in X^\mdiam$.

Every norm-attaining norm-one functional norms a
unit vector, after changing the sign of that vector
if necessary. Thus all such functionals belong to
$X^\mdiam$. By the Bishop--Phelps theorem,
norm-attaining functionals are norm dense in $X^*$.
Normalizing nonzero approximants shows that every
norm-one functional is a norm limit, and hence a
pointwise limit, of norm-attaining norm-one functionals.
Since $X^\mdiam$ is pointwise closed, it contains
the entire dual unit sphere.

Now let $X$ be an arbitrary nonzero normed space,
and let $\overline X$ be its completion. Its dual
is canonically isometric to $X^*$ and is therefore
strictly convex. The preceding argument applies
to $\overline X$.

For $w\in\overline X$, choose $w_k\in X$ with
$w_k\to w$. For every $x\in X$,
\[
\left|
\bigl(\|x-w_k\|-\|w_k\|\bigr)
-
\bigl(\|x-w\|-\|w\|\bigr)
\right|
\leq2\|w_k-w\|.
\]
Thus the restriction to $X$ of every internal profile
on $\overline X$ belongs to $X^\mdiam$.
Every metric functional on $\overline X$ is a
pointwise limit of such profiles. Restricting that
limit to $X$ and using pointwise closedness of
$X^\mdiam$ shows that its restriction also belongs
to $X^\mdiam$. In particular, every norm-one
functional in $X^*$ belongs to $X^\mdiam$.

For $\ell\in X^*\setminus\{0\}$, it follows that
\[
-\frac{\ell}{\|\ell\|}\in X^\mdiam,
\qquad
\ell=-\|\ell\|
\left(-\frac{\ell}{\|\ell\|}\right)\in\V_X.
\]
The zero functional also belongs to $\V_X$.

Finally, for $\ell\in X^*$,
\[
f^\mdiam(\ell)
=\sup_{x\in X}\{\ell(x)-f(x)\}
=f^*(\ell).
\]
Using only these linear tests in the biconjugate
formula therefore gives $f^{**}$. Since
$X^*\subseteq\V_X$,
\[
f^{**}\leq f^{\mdiam\mdiam}\leq f.
\]
If $f$ is proper, convex, and metrically lower
semicontinuous, Fenchel--Moreau gives $f^{**}=f$,
which proves the final assertion.
\end{proof}

The proposition identifies classical Fenchel conjugacy
within the metric-functional construction, but the full
metric biconjugate can differ from its linear-test
restriction. For example, on $\R$, let
\[
J(x)=(|x|-1)^2.
\]
Since $J$ is metrically lower semicontinuous and bounded
below, Proposition~\ref{prop:lsc-recovery} gives
$J^{\mdiam\mdiam}=J$. In particular,
\[
J^{\mdiam\mdiam}(0)=1.
\]
By contrast, the constant zero function is an affine
minorant of $J$, so $J^{**}\geq0$. Convexity of $J^{**}$
and the inequality $J^{**}\leq J$ give
\[
J^{**}(0)
\leq\frac12J^{**}(-1)+\frac12J^{**}(1)
\leq0.
\]
Therefore
\[
J^{**}(0)=0<1=J^{\mdiam\mdiam}(0).
\]

Thus linear tests recover classical convex analysis,
whereas the additional nonlinear tests can recover
features that the classical convex envelope does
not retain.

\bibliographystyle{alpha}
\bibliography{ref}
\end{document}